\documentclass[10pt,a4paper]{amsart}
\usepackage[T1]{fontenc}
\usepackage[utf8]{inputenc}
\usepackage{lmodern}
\usepackage{amsmath,amssymb,amsthm,graphicx,booktabs,microtype,needspace}
\usepackage{array,longtable}
\usepackage{float}
\usepackage{xcolor}

\usepackage[numbers,square,sort&compress]{natbib}
\usepackage{hyperref}
\newcommand{\Prob}{\mathbb P}
\newcommand{\E}{\mathbb E}
\newcommand{\Var}{\operatorname{Var}}
\newcommand{\R}{\mathbb R}
\newcommand{\1}{\mathbf 1}
\newtheorem{theorem}{Theorem}[section]
\newtheorem{proposition}[theorem]{Proposition}

\newtheorem{corollary}[theorem]{Corollary}
\theoremstyle{definition}
\newtheorem{definition}[theorem]{Definition}
\theoremstyle{remark}

\numberwithin{equation}{section}
\title[Delayed Bass martingales]{Win Martingales and the Delayed Halftime Principle}
\author{J.~Backhoff-Veraguas}
\author{M.~Beiglb\"ock}
\address[J.~Backhoff-Veraguas and M.~Beiglb\"ock]{Faculty of Mathematics, University of Vienna,
Oskar-Morgenstern-Platz 1, 1090 Vienna, Austria}
\email[J.~Backhoff-Veraguas]{julio.backhoff@univie.ac.at}
\email[M.~Beiglb\"ock]{mathias.beiglboeck@univie.ac.at}
\thanks{\textit{Funding.}  JB  gratefully acknowledges financial support from
FWF through P36835.  MB gratefully acknowledges financial support from
FWF through P34743, P35197, and FW506064 and from OeNB through AB1898311. XZ gratefully acknowledges financial support from NSF grant DMS-2508556.}
\author{G.~Liu}
\address[G.~Liu]{Georgia Institute of Technology, GA, USA}
\email{gliu361@gatech.edu}
\author{X.~Zhang}
\address[X.~Zhang]{Department of Finance and Risk Engineering, Tandon School of
Engineering, New York University, Brooklyn, NY, USA}
\email{xz1662@nyu.edu}

\date{}
\begin{document}
\begin{abstract}
Aldous's halftime principle suggests that the halftime win probability in
an initially even, high-scoring contest should be approximately uniform.
The Bass martingale is a Gaussian benchmark win martingale and realizes
this principle exactly.

In contrast, prediction-market data across different competitions show
more concentrated adjusted win probabilities at halftime, suggesting a
delayed effective halftime.
 As a possible explanation, we consider a
quadratic stochastic game in which trailing teams increase their scoring
effort while leaders play more conservatively. Its feedback equilibrium
produces an Ornstein--Uhlenbeck score difference. The resulting win
martingale is a \emph{delayed Bass martingale}: the Bass benchmark run on a
deterministic clock that lags behind game time. For a fixed initial win
probability, the mean-reversion rate is its only shape parameter and
determines this delay.

Calibrated delayed Bass martingales fit these marginal distributions
surprisingly well. In the NBA, WNBA, NCAA men's and women's basketball,
NFL and NHL, effective halftime lies near two-thirds of regulation time.
Adjusted market probabilities at the fitted times are close to uniform.

\end{abstract}

\maketitle

\section{Introduction}\label{sec:introduction}

\subsection{Overview}

A binary prediction contract pays one unit if a specified team wins.
As the game unfolds, its price records a changing assessment of the winner.
This makes live sports markets a useful setting in which to compare
martingale models with market quotes. We investigate how well simple win
martingales (i.e., martingales that are either 0 or 1 at a terminal time) describe the evolution of winning probabilities in six
competitions spanning basketball, American football and ice hockey.

\citet{Aldous2013} suggests a particularly simple benchmark:
in an initially even contest, the halftime winning probability should be
approximately uniform on $(0,1)$. A Brownian score with constant drift and
volatility gives rise to the \emph{Bass win martingale}, which satisfies the halftime principle exactly.
Across the above-mentioned competitions, market data suggest a different pattern.
At halftime, adjusted win
probabilities are more concentrated than the Bass benchmark predicts; an
approximately uniform law appears later in the game.

\begin{figure}[!ht]
 \centering
 \includegraphics[width=\textwidth]{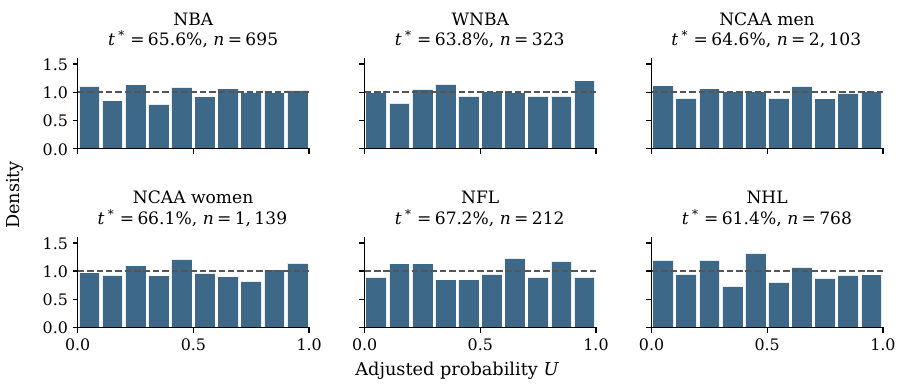}
 \caption{Market probabilities at effective halftime, adjusted for the
 pregame probability as in \eqref{eq:half-pit}. The dashed line is the uniform
 density.}
 \label{fig:cross-hist}

\end{figure}

Leading teams have an incentive to slow the game down and play more safely, while
trailing teams try to play faster and more aggressively. We capture
this behaviour in a linear-quadratic stochastic game: each team controls its
scoring effort and pays a quadratic cost for it.
 In the equilibrium we construct, leaders moderate their scoring
effort while trailing teams increase it. A symmetric specification gives a
constant-coefficient Ornstein--Uhlenbeck (OU) score process. The resulting associated
win martingale, which we call a \emph{delayed Bass martingale}, is a Bass win
martingale run on a slower deterministic clock. Mean reversion weakens the
effect of early scoring on the final result, so the uniform distribution
predicted for halftime appears only later in the game. Once the starting
value is fixed by the pregame price, this family has a single parameter
$\rho$. It determines both the delay and, for equally strong teams, how fast
a lead shrinks on average. Figure~\ref{fig:cross-hist} illustrates the empirical pattern:
across the six competitions, adjusted market probabilities are close to
uniform at a later time, near two-thirds of regulation.

\subsection{Setup}

Time is normalized to $[0,1]$. We write $\Phi$ and $\varphi$ for the standard normal
\emph{distribution function} and \emph{density}, with
$\Phi^{-1}(0)=-\infty$ and $\Phi^{-1}(1)=\infty$.
An adapted \emph{score-difference} process
$X=(X_t)_{0\le t\le1}$, viewed from team~I, determines the \emph{win-probability}
and \emph{probit coordinates}
\begin{align*}
 M_t:=\Prob(X_1>0\mid\mathcal F_t),\qquad
 Z_t:=\Phi^{-1}(M_t),\qquad 0\le t\le1.
\end{align*}
Write $p=M_0\in(0,1)$ and $z=\Phi^{-1}(p)=Z_0$. Throughout, $p$ and $z$ also
denote the initial values of the win-probability and probit processes of the
models below, such as $M^0$, $M^\rho$ and $Z^0$, $Z^\rho$.

A win probability moves significantly when the game is close and hardly at all when
one team is far ahead: near $0$ and $1$ a path looks calm, near $1/2$ it
looks volatile. The probit coordinate stretches the scale near $0$ and $1$
and undoes exactly this effect: in the Gaussian models below, $Z$ fluctuates
equally strongly at every level. This also makes win martingales with
different initial values easy to compare: changing $p$ only shifts the
probit process by a deterministic function, and
$\Var(Z_t\mid Z_0=\Phi^{-1}(p))$ is independent of $p$.

\Needspace{11\baselineskip}
\subsection{The Bass martingale}

Let $W$ be a Brownian motion with respect to $(\mathcal F_t)$.
For teams playing at constant scoring rates, the diffusion benchmark is a
Brownian score $X^0$. The superscript ($0$ here, $\rho$ below) labels the
model; we use it for the score $X$, the win probability $M$ and the probit
$Z$ alike. With $X_0^0=0$, $\sigma>0$ and
$\mu/\sigma=z$, for $t \in [0,1)$, these coordinates satisfy
\begin{align}
 dX_t^0&=\mu\,dt+\sigma\,dW_t, \quad
 M_t^0=\Prob(X_1^0>0\mid\mathcal F_t)=\Phi(Z_t^0),\quad
 Z_t^0=\frac{z+W_t}{\sqrt{1-t}}.
 \label{eq:bass}
\end{align}
At the terminal time, $M_1^0=\1_{\{z+W_1>0\}}$. This is the Bass martingale started at
$p$ and finishing in the Bernoulli law with parameter $p$ (see \citet{Bass1983}), which we will simply call Bass martingale throughout.
When $p=1/2$, \eqref{eq:bass} shows that $M_{1/2}^0$ is uniform, since
$W_{1/2}/\sqrt{1/2}$ is standard normal.

\begin{figure}[!htbp]
 \centering
 \includegraphics[width=\textwidth]{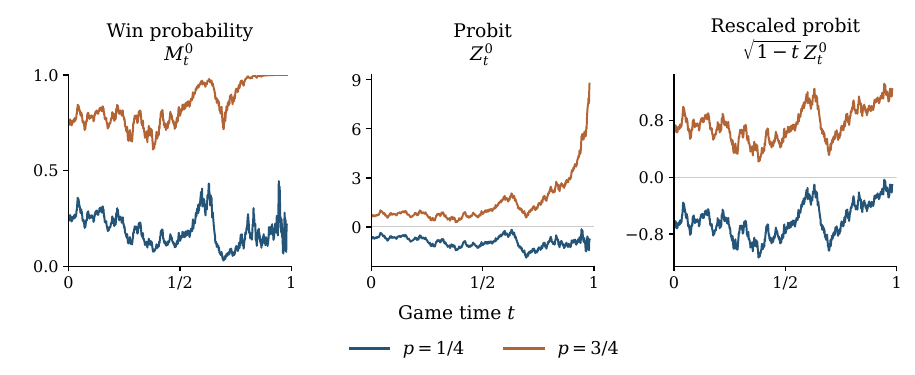}
 \caption{Two Bass martingales driven by the same Brownian path, with
 initial values $1/4$ and $3/4$. The raw probit separation varies with
 time; after multiplication by $\sqrt{1-t}$, the paths are vertical
 translates. The paths are simulated illustrations, shown before time one.}
 \label{fig:bass-probit}
\end{figure}

For two initial values $p_1$ and $p_2$, write $z_j=\Phi^{-1}(p_j)$.
Using the same Brownian path gives
$Z_t^0(p_2)-Z_t^0(p_1)=(z_2-z_1)/\sqrt{1-t}$.
Thus the random fluctuations are identical, while the separation is
deterministic. The rescaled probit paths $\sqrt{1-t}\,Z_t^0(p_j)=z_j+W_t$
are exactly parallel; Figure~\ref{fig:bass-probit} compares these coordinates.

\subsection{Delayed Bass martingales}

Teams adjust their risk-taking as the score changes. A trailing team
pursues scoring opportunities more aggressively, accepting greater exposure
to its opponent, while a leading team protects its advantage by playing
more conservatively. These responses tend to counteract an existing lead.
The feedback equilibrium in Section~\ref{sec:game} formalizes this adjustment
and leads to the score equation
\begin{align}
 dX_t^\rho=(\mu-\rho X_t^\rho)\,dt+\sigma\,dB_t,\qquad X_0^\rho=0,
 \quad \rho,\sigma>0.
 \label{eq:ou}
\end{align}
Here $B$ is a Brownian motion with respect to $(\mathcal F_t)$, $\mu$ is the
strength difference between the two teams, and $\rho$, the rate of mean
reversion, measures how strongly a lead is pulled back.

We denote its win martingale by $M^\rho$ and call it a
\emph{delayed Bass martingale}.
Importantly, for fixed initial price $p$, $\rho$ is the \emph{only shape parameter} of the law of $M^\rho$:
the terminal Gaussian law shows that the initial condition $M_0^\rho=p$,
that is, $Z_0^\rho=z$, uniquely determines the ratio
 \begin{align}\label{eq:initial-ratio}
 \frac{\mu}{\sigma}
   =z\sqrt{\frac{\rho}{2\tanh(\rho/2)}}.
 \end{align}
Dividing \eqref{eq:ou} by $\sigma$ shows that, for fixed $\rho$, scores with
the same ratio $\mu/\sigma$ and Brownian driver differ only by a positive
scale factor. They therefore induce the same win martingale.
In applications, $p$ is the last market price before the start of the game,
and $\sigma$, estimated from score data, converts a lead in points or score into a
model probability.

\subsection{A deterministic time change}

As its name suggests, the delayed Bass martingale is a time-changed version
of the Bass martingale. The clock is easiest to see by comparing the
variances of the probit processes.

\begin{figure}[!htbp]
 \centering
 \includegraphics[width=.72\textwidth]{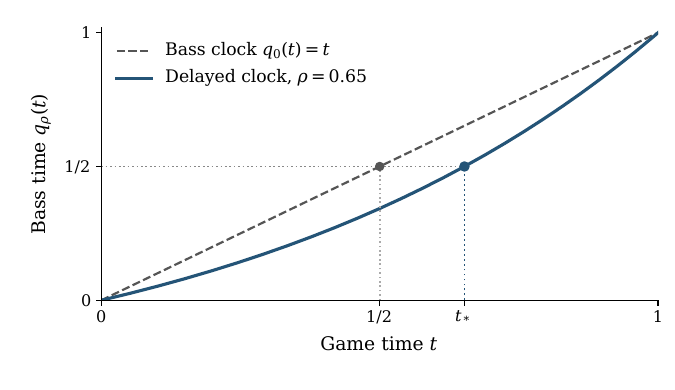}
 \caption{The delayed Bass clock for $\rho=0.65$. The clock reaches $1/2$
 at effective halftime $t_*\approx0.6522$, later than the Bass benchmark
 $q_0(t)=t$. The dotted guides compare the two times.}
 \label{fig:bass-clock}
\end{figure}

Irrespective of the initial probability $p$, these variances are
\begin{align*}
 \Var(Z_s^0)=\frac{s}{1-s},\qquad
 \Var(Z_t^\rho)
   =\frac{e^{2\rho t}-1}{e^{2\rho}-e^{2\rho t}},\qquad 0\le s,t<1.
\end{align*}
Matching these variances defines the deterministic clock
\begin{align}
 q_\rho(t):=\frac{e^{2\rho t}-1}{e^{2\rho}-1},\qquad 0\le t\le1,
 \label{eq:revealed}
\end{align}
so $ \Var(Z_t^\rho)=\Var(Z_{q_\rho(t)}^0)$. 
Early scoring shocks are discounted by subsequent mean reversion, so the
clock runs behind game time: $q_\rho(t)<t$ between the endpoints.
Figure~\ref{fig:bass-clock} illustrates this lag.

\begin{theorem}\label{thm:clock}
The process $\big(M^\rho_{q_\rho^{-1}(s)}\big)_{0\le s\le1}$ is a Bass
martingale.
\end{theorem}
The Brownian motion that drives the time-changed process is not $B$ itself;
it is constructed in Section~\ref{sec:proofs}.

\subsection{Delayed halftime}

Since $q_\rho(t)<t$, the representation already suggests a delayed halftime
principle. In probit coordinates, the \emph{effective halftime} is the unique
time $t_*$ at which $\Var(Z_{t_*}^\rho)=1$, the Bass probit variance at ordinary
halftime. Thus
\begin{align}
 t_* =q_\rho^{-1}(1/2)
     =\frac12+\frac{\log\cosh\rho}{2\rho}.
 \label{eq:halftime}
\end{align}

\begin{corollary}\label{cor:halftime}
Given $p\in(0,1)$ and $z=\Phi^{-1}(p)$, $Z_{t_*}^\rho\sim N(\sqrt2\,z,1)$, so
$\Phi(Z_{t_*}^\rho-\sqrt2\,z)$ is uniform on $(0,1)$.
The unadjusted $M_{t_*}^\rho$ is uniform exactly when $p=1/2$, or equivalently $z=0$.
Moreover, $t_*>1/2$ and $\Var(Z_{1/2}^\rho)=e^{-\rho}$.
\end{corollary}

\Needspace{6\baselineskip}
To pool games with different initial probabilities, we center each probit
coordinate at its effective-halftime mean. For an observed market price $P^i_t$ and pregame
price $p^i$, write $z^i=\Phi^{-1}(p^i)$ and define the \emph{adjusted
price} $U^i_t$ by
\begin{align}
 U^i_t=\Phi\big(\Phi^{-1}(P^i_t)-\sqrt2\,z^i\big).
 \label{eq:half-pit}
\end{align}
For a delayed Bass martingale this transform is uniform at $t_*$ for
every initial probability $p$.

\subsection{Evidence across competitions}

\begin{figure}[!htbp]
 \centering
 \includegraphics[width=\textwidth]{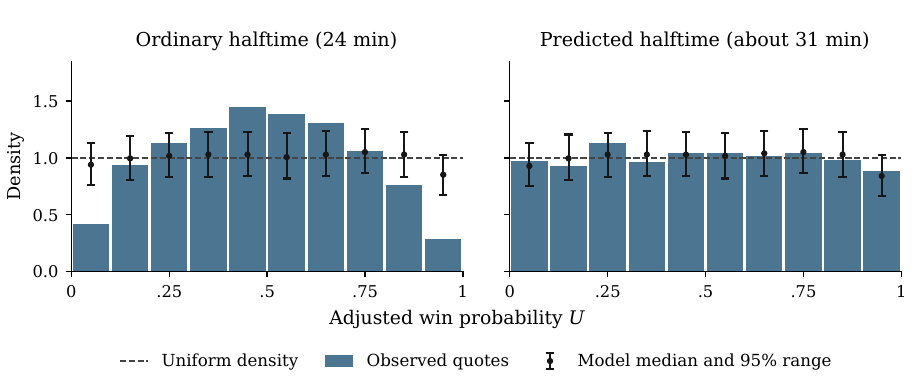}
 \caption{Adjusted NBA prices at ordinary and score-predicted effective halftime, for the same 904 games. Bars show observed densities; points and whiskers show model medians and pointwise 95\% simulation ranges. The dashed line is the uniform density. Price rounding, endpoint limits and quote timing mean the ranges need not be centred on one. See Section~\ref{sec:delayed-halftime-distribution} for details.}
 \label{fig:bass-delayed-observed}
\end{figure}

We first fit an OU score model using scores and pregame quotes from 1,367 NBA games. The estimated mean-reversion rate determines effective halftime through \eqref{eq:halftime}; the full-sample fit gives $t_*\approx0.6504$, or 31.22 of the 48 regulation minutes. Figure~\ref{fig:bass-delayed-observed} compares adjusted market prices in 904 games at ordinary halftime and near the effective halftime predicted from score fits on other games. The prices are concentrated around the centre at ordinary halftime, but their adjusted distribution is approximately uniform at the predicted later time.

We then use a different approach for all six competitions: we estimate effective halftime directly from market prices, as the time when the variance of the adjusted probit reaches one. We fit this time on training games and assess the distribution on other games. The full-sample estimates range from 61.4\% to 67.2\% of regulation time. Across the 5,240 games used for the comparison at both times, the adjusted probit variance in each competition rises from $0.552$--$0.696$ at ordinary halftime to $0.953$--$1.087$ near its fitted effective halftime, and the adjusted prices become approximately uniform. Thus both approaches place effective halftime near two-thirds of regulation.

Both comparisons use market prices as probability forecasts. Outcome-based calibration checks provide supporting evidence for this interpretation in the sample with $0.2<p<0.8$ (Section~\ref{sec:market-calibration}). This is consistent with earlier evidence on the calibration of prediction-market prices \citep{WolfersZitzewitz2004,PageClemen2013,BurgiDengWhelan2025}.

\subsection{Outline of the paper}

The rest of the paper is organized as follows. Section~\ref{sec:literature} relates the construction to previous work.
Sections~\ref{sec:proofs} and \ref{sec:game} establish the information clock
and the stochastic-game equilibrium. Section~\ref{sec:empirical} gives the
NBA score calibration and extends the empirical comparison to all six
competitions.  Section~\ref{sec:conclusion} concludes the paper.

\section{Relation to the literature}\label{sec:literature}

\subsection{Gaussian scores and the halftime principle}

The Brownian score model has a direct precedent in \citet{Stern1994}, who
derives win probabilities from the current score and remaining time and
compares the model with NBA results. \citet{Aldous2013} formulates the
halftime price principle and gives its elementary probabilistic proof:
independent, identically distributed, symmetric continuous score differences
in the two halves produce a uniform halftime win probability. The condition
that a contest is initially even does not suffice by itself. Our starting
point is that, in market data, the uniform distribution appears only later
in the game, not at halftime.

Motivated by NBA win-probability forecasts, \citet{Gelman2026} independently
notes uniform halftime histograms for an initially even Brownian score
model. Gelman's histograms are based on simulated model probabilities,
whereas the delay documented here appears in market prices.

\citet{ArchakIpeirotis2009} derive Gaussian conditional-probability dynamics
from latent ability diffusions, allow deterministic volatility to change the
clock, and compare their volatility predictions with InTrade data. Their
model also gives a uniform price distribution at variance-weighted halftime
for an initially even contest. In our model, the clock comes instead from
mean reversion of the score, which we derive from a stochastic game, and we
compare the resulting delayed halftime across competitions. For the NBA we
can in addition fit the model to scores and pregame prices alone and then
test it against later market prices.

The associated conditional-probability process is the Bernoulli case of
the construction of \citet{Bass1983}. The term \emph{Bass martingale}
is used in recent work on multidimensional existence \citep{BassExistence2026},
the Bass functional and its gradient flow
\citep{BassFunctional2025,BassGradientFlow2025}, and geometric analogues
\citep{GeometricBass2025}. Replacing the Brownian score by an OU score only
changes the deterministic weights with which the noise enters the final
score. If time is measured by the fraction of the final-score variance
revealed so far, the win martingale becomes a Bass martingale. Other
Gaussian score models can lead to the same time change, so the law of the
win martingale alone cannot tell how the scores are actually generated.

\subsection{Bounded Gaussian martingales and dynamic interpolation}

A particularly close connection is with the $\Phi$-martingale of
\citet{JeanblancVrins2018}, developed for bounded financial quantities,
including conditional survival probabilities. Their homogeneous process has
diffusion coefficient $\varphi(\Phi^{-1}(m))$, up to a constant scale.
Our clock representation yields
\begin{align}
 dM_t^\rho&=\gamma_\rho(t)\varphi\big(\Phi^{-1}(M_t^\rho)\big)\,dB_t,
 &
 \gamma_\rho(t)^2
 &=\frac{q_\rho'(t)}{1-q_\rho(t)}
   =\frac{2\rho}{e^{2\rho(1-t)}-1},\qquad t<1.
 \label{eq:literature-phi}
\end{align}
Thus delayed Bass martingales belong to this known Gaussian bounded-martingale family.
The homogeneous $\Phi$-martingale is obtained by using time
$s=-\log(1-q_\rho(t))$. What is new here is the interpretation of this time
change: it comes from mean reversion of the score, and it can be compared
with game time in data.

Bass also has an optimal-transport interpretation.
Stretched Brownian motion is introduced in \citep{BackhoffEtAl2020} through
the martingale Benamou--Brenier problem. For a deterministic initial value,
its optimizer is the Bass martingale with the prescribed terminal law. This
optimization problem singles out one martingale connecting the initial and
the terminal law. Our score dynamics instead determine the speed at which a
given Bass martingale is run; the optimality of the Bass martingale says
nothing about its time changes.

Entropy gives another selection principle. The classical Schr\"odinger
problem minimizes relative entropy subject to endpoint constraints; see
\citet{Leonard2014}. In the win-martingale setting, Aldous's maximum-entropy
problem is solved in \citep{BackhoffBeiglboeck2024,BackhoffWangZhang2024} through specific relative
entropy. The optimizer has diffusion coefficient
$\sin(\pi m)/(\pi\sqrt{1-t})$, which differs from
\eqref{eq:literature-phi} in its dependence on the current probability.
Our clock is derived from score dynamics; we do not claim that it is optimal
for any entropy criterion. These comparisons show that two modeling choices
can be made separately: the shape of the win martingale and the speed at
which it is run.

\subsection{Strategic play and the interpretation of prices}

Score-dependent tactics have independent support in sports modeling.
\citet{GoldmanRao2013} study how the value of risk changes with the lead and
time remaining, and compare the implied shot-selection incentives with NBA
play. Our game is simpler: teams control only the drift of the score
difference, not its volatility. Since payoffs are quadratic in the lead and
in effort, the equilibrium strategies are affine functions of the current
score, as is standard for linear-quadratic differential games
\citep{BasarOlsder1999}. The game shows which preferences lead to a
mean-reverting score. It does not show that teams actually have these
preferences, and it does not solve the game in which each team only
maximizes its probability of winning.

The distinction between model probabilities and traded prices is equally
relevant. \citet{WolfersZitzewitz2006} give conditions under which binary
contract prices reflect traders' mean beliefs and explain the roles of risk
preferences and belief heterogeneity. Here $M^\rho$ is a conditional probability
under the score model. Treating an observed price as $M^\rho$ therefore
requires assumptions about how the market prices the contract and what
information it has; in particular, the probabilities implied by prices need
not be the actual probabilities of the outcomes. We use market prices to
test the score model; whether the model predicts actual winners well is a
separate question.

\subsection{Dynamic forecasts and prediction-market evidence}

\citet*{YehRiceDubin2022} develop tools for evaluating continuously updated
NBA forecasts, including calibration and comparative predictive skill.
Such tools measure forecasts against actual results, whereas we compare a
score model with market prices.

Earlier, \citet{Page2012} documents exaggerated late-game comeback
probabilities in sports prediction markets.

Recent work also studies the response of Kalshi prices to evolving game
states. \citet{AngeliniDeAngelis2026} compare minute-by-minute prices with an
out-of-sample probability benchmark; they find that prices at first react
only partly to new information and then drift. \citet*{LeeEtAl2026} study trade-level
responses to scoring events in NBA and NFL contracts. They report
short-horizon underreaction and no robust net profit for their tested rule
under conservative trading costs. They study how fast prices react to news.
We instead study, in six competitions, when the distribution of prices
reaches its halftime form, and, for the NBA, whether mean reversion of the
score explains this timing.

\section{The information clock}\label{sec:proofs}
\begin{proof}[Proof of Theorem~\ref{thm:clock}]
The unique solution to \eqref{eq:ou} is given by 
\begin{align}\label{eq:ou_solution}
X_t^{\rho}=\mu \int_0^t e^{-\rho(t-u)} \, du + \sigma \int_0^t e^{-\rho(t-u)} \, dB_u.
\end{align}
To compute the conditional probability that $X_1^\rho>0$, split the integrals at time $t$:
\begin{align}\label{eq:X_decomposition}
X_1^{\rho}=e^{-\rho(1-t)} X_t^{\rho}+ \frac{\mu}{\rho}(1- e^{-\rho(1-t)} )+ \sigma \int_t^1 e^{-\rho(1-u)} \, dB_u,
\end{align}
where the last term is independent of $\mathcal{F}_t$ and Gaussian distributed with mean zero and variance $ \frac{ \sigma^2(1- e^{-2\rho(1-t)})}{2\rho}$.  Consequently, 
\begin{align*}
X_1^{\rho} \mid \mathcal{F}_t \sim N \left(e^{-\rho(1-t)} X_t^{\rho}+ \frac{\mu}{\rho}(1- e^{-\rho(1-t)} ), \frac{ \sigma^2(1- e^{-2\rho(1-t)})}{2\rho}\right),
\end{align*}
and thus 
\begin{align}\label{eq:score-to-prob-calibration}
 M_t^\rho=\mathbb P(X_1^\rho >0 \mid \mathcal{F}_t ) =\Phi\bigg(
 \frac{e^{-\rho(1-t)}X_t^\rho+(\mu/\rho)(1-e^{-\rho(1-t)})}
 {\sigma\sqrt{(1-e^{-2\rho(1-t)})/(2\rho)}}\bigg),\qquad t<1.
\end{align}

Defining $\mathfrak{m}:=  \mathbb E[X_1^{\rho}] = \mu(1-e^{-\rho})/\rho$, $\mathfrak{s}^2:=\Var(X_1^\rho)=    \sigma^2(1-e^{-2\rho})/(2\rho)$, $$W_{q_\rho(t)}:=(\sigma/\mathfrak{s})\int_0^t e^{-\rho(1-u)}\,dB_u, \quad t \in [0,1],$$
by direct computation, we get a compact formula
\begin{align}\label{eq:WMformula}
M_t^{\rho} =\Phi\left((\mathfrak{m}/\mathfrak{s}+W_{q_\rho(t)})/\sqrt{1-q_\rho(t)} \right).
\end{align}

The process $W_s$ is a martingale w.r.t. the filtration $\mathcal{G}_s:=\mathcal{F}_{q_{\rho}^{-1}(s)}$, and $\langle W\rangle_s=s$. Hence, $(W_s)$ is a Brownian motion with respect to $(\mathcal{G}_s)$. Therefore, after time change, $$M^{\rho}_{q_{\rho}^{-1}(s)}= \Phi\left((\mathfrak{m}/\mathfrak{s}+W_s)/\sqrt{1-s} \right)$$
is equal in law to the Bass martingale $M^0$ with $\mu/\sigma=\mathfrak{m}/\mathfrak{s}$ as defined in \eqref{eq:bass}.

\end{proof}

\begin{proof}[Proof of Corollary~\ref{cor:halftime}]
According to \eqref{eq:WMformula},
$Z_t^\rho=(\mathfrak{m}/\mathfrak{s}+W_{q_\rho(t)})/\sqrt{1-q_\rho(t)}$, and hence
\begin{align}
 Z_t^\rho\sim N\bigg(\frac{\mathfrak{m}/\mathfrak{s} }{\sqrt{1-q_\rho(t)}},
                         \frac{q_\rho(t)}{1-q_\rho(t)}\bigg),\qquad t<1.
 \label{eq:probit-law}
\end{align}
At $q_\rho(t_*)=1/2$, $Z^{\rho}_{t_*}$ is Gaussian distributed with mean $\sqrt2\,\mathfrak{m}/\mathfrak{s}$
and variance $1$. Hence $\Phi (Z^{\rho}_{t_*}-\sqrt2\,\mathfrak{m}/\mathfrak{s}  )$ is uniformly distributed on $(0,1)$. 
Since $\mathfrak{m}/\mathfrak{s}=z$, the unadjusted $M_{t_*}^\rho=\Phi(Z_{t_*}^\rho)$ is uniform on $(0,1)$ if and only if $Z_{t_*}^\rho\sim N(0,1)$, that is, if and only if $z=0$, or equivalently $p=1/2$.

Solving $q_\rho(t_*)=1/2$ gives \eqref{eq:halftime}. Since $q_\rho$ is
strictly convex with $q_\rho(0)=0$ and $q_\rho(1)=1$, we have
$q_\rho(1/2)<1/2$, hence $t_*>1/2$. Finally, $q_\rho(1/2)=1/(1+e^{\rho})$, so
\eqref{eq:probit-law} gives $\Var(Z_{1/2}^\rho)=e^{-\rho}$.
\end{proof}

The decomposition of $X_1^\rho$ \eqref{eq:X_decomposition} in the proof of Theorem~\ref{thm:clock} also
identifies the time change in \eqref{eq:revealed} and the probit variance as
\begin{align*}
 q_\rho(t)=\frac{\Var(\E[X_1^\rho\mid\mathcal F_t])}{\Var(X_1^\rho)},\qquad
 \Var(Z_t^\rho)=\frac{q_\rho(t)}{1-q_\rho(t)},\quad t<1.
\end{align*}
Thus $q_\rho(t)$ is the fraction of the variance of the final score that is
explained by the information available at time $t$. The score-to-probability map used in calibration is \eqref{eq:score-to-prob-calibration}.
At $\rho=0$, we have $q_0(t)=t$ and
$M_t^0=\Phi((X_t^0+\mu(1-t))/(\sigma\sqrt{1-t}))$.

For initially even games, the concentration of $M_{1/2}^\rho$  is  directly visible.
If $G$ is standard normal and $0<v<1$, then
$|\Phi(\sqrt v\,G)-1/2|\le|\Phi(G)-1/2|$. Therefore for any $\rho>0$ and $ a \in (1/2,1)$, according to \eqref{eq:probit-law}, $\mathbb P (M_{1/2}^{\rho} \in [1-a,a] ) \geq \text{Leb}([1-a,a])$. So the distribution of $M_{1/2}^\rho$ is more concentrated than the uniform distribution over $[0,1]$. More generally, for $z=0$ and $0<t<1$,
change of variables gives the density of the distribution of $M_t^{\rho}$ 
\begin{align*}
 f_t(m)=\sqrt{\frac{1-q_\rho(t)}{q_\rho(t)}}\,
 \exp\bigg\{\bigg(1-\frac1{2q_\rho(t)}\bigg)
                   \big(\Phi^{-1}(m)\big)^2\bigg\},
 \qquad 0<m<1.
\end{align*}

The parameter $\rho$ also controls the decay of leading scores. With $\bar x=\mu/\rho$,
the analogue of \eqref{eq:X_decomposition} on $[t,t+h]$ gives
\begin{align*}
 \E[X_{t+h}^\rho - \bar x \mid\mathcal F_t]
       =e^{-\rho h}(X_t^\rho-\bar x).
\end{align*}
For equal teams, the conditional expected lead after time $h$ is $e^{-\rho h}X_t^\rho$.
The effective halftime $t_*$ in \eqref{eq:halftime} is a strictly increasing function of $\rho$,
which increases from $1/2$ as $\rho\downarrow0$ to $1$ as $\rho\to\infty$. Thus any $t_*$ in $(1/2,1)$
determines a unique positive $\rho$.

\section{A stochastic game for score dynamics}\label{sec:game}

In this section, we show that our dynamic model of score difference \eqref{eq:ou} can be interpreted as an equilibrium of a linear-quadratic stochastic game. 

Suppose that $(X_t)_{t \in [0,1]}$, the difference in score in favor of team~$\mathrm{I}$, follows the dynamics
\begin{align}\label{eq:score-difference}
    dX_t=(\mu+u^{\mathrm{I}}(t,X_t)-u^{\mathrm{II}}(t,X_t)) \, dt + \sigma \, dB_t, \quad X_0=x_0 \in \R.
\end{align}
Here $\mu \in \R$ is the difference in strength between the two teams. The controls $u^{\mathrm{I}}$ and $u^{\mathrm{II}}$ are real-valued measurable functions on $[0,1] \times \R$ representing the efforts of teams~$\mathrm{I}$ and~$\mathrm{II}$, respectively. 

For $i \in \{\mathrm{I},\mathrm{II}\}$, let $\theta_i, \Theta_i, \psi_i, \Psi_i, r_i$ be positive coefficients. Team~$\mathrm{I}$ aims to maximize the expected utility 
\begin{align*}
    J_{\mathrm{I}}(u^{\mathrm{I}},u^{\mathrm{II}})= \mathbb E \left[ \int_0^1 \theta_{\mathrm{I}} X_t-\frac{\psi_{\mathrm{I}}}{2}X_t^2 - \frac{r_{\mathrm{I}}}{2}(u^{\mathrm{I}}(t,X_t))^2 \,dt + \Theta_{\mathrm{I}} X_1 -\frac{\Psi_{\mathrm{I}}}{2} X_1^2\right],
\end{align*}
while team~$\mathrm{II}$ aims to maximize 
\begin{align*}
    J_{\mathrm{II}}(u^{\mathrm{I}},u^{\mathrm{II}})= \mathbb E \left[ \int_0^1 -\theta_{\mathrm{II}} X_t-\frac{\psi_{\mathrm{II}}}{2}X_t^2 - \frac{r_{\mathrm{II}}}{2}(u^{\mathrm{II}}(t,X_t))^2 \,dt - \Theta_{\mathrm{II}} X_1 -\frac{\Psi_{\mathrm{II}}}{2} X_1^2\right].
\end{align*}
Here, $\theta_i$ and $\Theta_i$ describe how each team's utility depends on the score difference, while $r_i$ is the coefficient for the quadratic cost of control. In particular, $\psi_i,\Psi_i>0$ mean that the further a team is ahead, the less incentive it has to extend its lead. This is the main reason for the mean-reverting behavior. 

\begin{definition}
\begin{itemize}
 \item[\emph{(i)}]   A pair of measurable functions $(u^{\mathrm{I}},u^{\mathrm{II}})$ is admissible if there exists a unique strong solution to \eqref{eq:score-difference}. 
\item[\emph{(ii)}] A pair of admissible controls $(u^{\mathrm{I}*},u^{\mathrm{II}*})$ is said to be an equilibrium if $$J_{\mathrm{I}}(u^{\mathrm{I}*},u^{\mathrm{II}*})>-\infty, \qquad J_{\mathrm{II}}(u^{\mathrm{I}*},u^{\mathrm{II}*})>-\infty,$$ and for any admissible Markov controls $(u^{\mathrm{I}},u^{\mathrm{II}*})$, $(u^{\mathrm{I}*},u^{\mathrm{II}})$, 
\begin{align*}
J_{\mathrm{I}}(u^{\mathrm{I}*},u^{\mathrm{II}*}) \geq J_{\mathrm{I}}(u^{\mathrm{I}}, u^{\mathrm{II}*}), \quad J_{\mathrm{II}}(u^{\mathrm{I}*},u^{\mathrm{II}*}) \geq J_{\mathrm{II}}(u^{\mathrm{I}*}, u^{\mathrm{II}}).
\end{align*}
\end{itemize}    
\end{definition}

It is well known that equilibria of linear-quadratic stochastic games are characterized by Riccati equations. For completeness, we provide a concise argument. The coupled Riccati
equations are
\begin{equation}\label{eq:game-riccati}
\begin{aligned}
    \dot p_{\mathrm{I}}(t)
    &=
    \frac{p_{\mathrm{I}}(t)^2}{r_{\mathrm{I}}}
    +\frac{2p_{\mathrm{I}}(t)p_{\mathrm{II}}(t)}{r_{\mathrm{II}}}
    -\psi_{\mathrm{I}},
    &\qquad p_{\mathrm{I}}(1)&=\Psi_{\mathrm{I}},\\
    \dot p_{\mathrm{II}}(t)
    &=
    \frac{p_{\mathrm{II}}(t)^2}{r_{\mathrm{II}}}
    +\frac{2p_{\mathrm{I}}(t)p_{\mathrm{II}}(t)}{r_{\mathrm{I}}}
    -\psi_{\mathrm{II}},
    &p_{\mathrm{II}}(1)&=\Psi_{\mathrm{II}}.
\end{aligned}
\end{equation}
The existence of solution to \eqref{eq:game-riccati} follows from \citet[Section~II]{FreilingJankAbouKandil1996}, and the uniqueness follows from
\cite[Theorem~2.2]{Teschl2012}.
With these continuous coefficients, the following linear system also has a unique solution on $[0,1]$.
\begin{equation}\label{eq:game-linear}
\begin{aligned}
    \dot q_{\mathrm{I}}(t)
    &=
    \left(\frac{p_{\mathrm{I}}(t)}{r_{\mathrm{I}}}+\frac{p_{\mathrm{II}}(t)}{r_{\mathrm{II}}}\right)q_{\mathrm{I}}(t)
    +p_{\mathrm{I}}(t)\left(\mu+\frac{q_{\mathrm{II}}(t)}{r_{\mathrm{II}}}\right)
    -\theta_{\mathrm{I}},
    &   q_{\mathrm{I}}(1)&=\Theta_{\mathrm{I}},\\
    \dot q_{\mathrm{II}}(t)
    &=
    \left(\frac{p_{\mathrm{I}}(t)}{r_{\mathrm{I}}}+\frac{p_{\mathrm{II}}(t)}{r_{\mathrm{II}}}\right)q_{\mathrm{II}}(t)
    +p_{\mathrm{II}}(t)\left(\mu+\frac{q_{\mathrm{I}}(t)}{r_{\mathrm{I}}}\right)
    +\theta_{\mathrm{II}},
    &q_{\mathrm{II}}(1)&=-\Theta_{\mathrm{II}}.
\end{aligned}
\end{equation}
The resulting equilibrium Markov controls are
\begin{equation}\label{eq:game-feedback}
    u^{\mathrm{I}*}(t,X^*_t)
    =
    \frac{q_{\mathrm{I}}(t)-p_{\mathrm{I}}(t)X_t^*}{r_{\mathrm{I}}},
    \qquad
    u^{\mathrm{II}*}(t,X^*_t)
    =
    \frac{p_{\mathrm{II}}(t)X_t^*-q_{\mathrm{II}}(t)}{r_{\mathrm{II}}}.
\end{equation}
Consequently, the equilibrium score difference satisfies
\begin{equation}\label{eq:game-ou}
    dX_t^*
    =
    \left[
        \mu+\frac{q_{\mathrm{I}}(t)}{r_{\mathrm{I}}}+\frac{q_{\mathrm{II}}(t)}{r_{\mathrm{II}}}
        -\left(\frac{p_{\mathrm{I}}(t)}{r_{\mathrm{I}}}+\frac{p_{\mathrm{II}}(t)}{r_{\mathrm{II}}}\right)X_t^*
    \right]dt
    +\sigma\,dB_t.
\end{equation}
\begin{proposition}\label{prop:equilibrium}
    The Markov controls $(u^{\mathrm{I}*},u^{\mathrm{II}*})$ defined in \eqref{eq:game-feedback} form an equilibrium.
\end{proposition}

\begin{corollary}\label{coro:recover_OU}
Take $r>0$, $\Theta>r|\mu|$, and set coefficients
\[
r_{\mathrm{I}}=r_{\mathrm{II}}=r,\qquad
\Psi_{\mathrm{I}}=\Psi_{\mathrm{II}}=\frac{r\rho}{2},\qquad
\psi_{\mathrm{I}}=\psi_{\mathrm{II}}=\frac{3r\rho^2}{4},
\]
\[
\Theta_{\mathrm{I}}=\Theta_{\mathrm{II}}=\Theta,\qquad
\theta_{\mathrm{I}}=\frac{\rho}{2}(\Theta+r\mu),\qquad
\theta_{\mathrm{II}}=\frac{\rho}{2}(\Theta-r\mu).
\]
Then  the
equilibrium score difference \eqref{eq:game-ou} satisfies \eqref{eq:ou}.
\end{corollary}

\begin{proof}[Proof of Proposition~\ref{prop:equilibrium}]
We only prove the inequality $J_{\mathrm{I}}(u^{\mathrm{I}*},u^{\mathrm{II}*}) \geq J_{\mathrm{I}}(u^{\mathrm{I}}, u^{\mathrm{II}*})$. The other one can be proved similarly. Let us take
\[
\dot c(t)=\frac{\sigma^2}{2}p_{\mathrm{I}}(t)
-\left(\mu+\frac{q_{\mathrm{II}}(t)}{r_{\mathrm{II}}}\right)q_{\mathrm{I}}(t)
-\frac{q_{\mathrm{I}}(t)^2}{2r_{\mathrm{I}}},
\quad c(1)=0,
\]
and the value function for team~$\mathrm{I}$ when team~$\mathrm{II}$ adopts the strategy $u^{\mathrm{II}*}$
\[V(t,x)=-\frac12p_{\mathrm{I}}(t)x^2+q_{\mathrm{I}}(t)x+c(t).\]
The Riccati and linear equations \eqref{eq:game-riccati}, \eqref{eq:game-linear} imply that, for every $a\in\mathbb R$,
\[
\begin{aligned}
&\partial_t V(t,x)+\frac{\sigma^2}{2}V_{xx}(t,x)
+\bigl(\mu+a-u^{\mathrm{II}*}(t,x)\bigr)V_x(t,x)+\theta_{\mathrm{I}}x-\frac{\psi_{\mathrm{I}}}{2}x^2-\frac{r_{\mathrm{I}}}{2}a^2
\\
&=-\frac{r_{\mathrm{I}}}{2}\bigl(a-u^{\mathrm{I}*}(t,x)\bigr)^2.
\end{aligned}
\]
Moreover, $V(1,x)=\Theta_{\mathrm{I}}x-\frac{\Psi_{\mathrm{I}}}{2}x^2$.

Take an arbitrary admissible pair $(u^{\mathrm{I}},u^{\mathrm{II}*})$, with state dynamics
\[    
dX_t=(\mu+u^{\mathrm{I}}(t,X_t)-u^{\mathrm{II}*}(t,X_t))\,dt +\sigma \, dB_t.
\]
Then by direct computation
\[
\begin{aligned}
J_{\mathrm{I}}&(u^{\mathrm{I}},u^{\mathrm{II}*})
=\frac{\theta_{\mathrm{I}}^2}{2\psi_{\mathrm{I}}}
+\frac{\Theta_{\mathrm{I}}^2}{2\Psi_{\mathrm{I}}}\\
&-\mathbb E\left[
\int_0^1\left\{
\frac{\psi_{\mathrm{I}}}{2}
\left(X_t-\frac{\theta_{\mathrm{I}}}{\psi_{\mathrm{I}}}\right)^2
+\frac{r_{\mathrm{I}}}{2}u^{\mathrm{I}}(t,X_t)^2
\right\}\,dt
+\frac{\Psi_{\mathrm{I}}}{2}
\left(X_1-\frac{\Theta_{\mathrm{I}}}{\Psi_{\mathrm{I}}}\right)^2
\right].
\end{aligned}
\]
There is nothing to prove if $J_{\mathrm{I}}(u^{\mathrm{I}},u^{\mathrm{II}*})=-\infty$.
If it is finite, each nonnegative term inside the expectation
is integrable. By elementary inequalities, we obtain
\[
\mathbb E\int_0^1(X_t^2+u^{\mathrm{I}}(t,X_t)^2)\,dt
+\mathbb E X_1^2<\infty.
\]

Therefore by It\^{o}'s formula, $V(t,X_t)$ is a semimartingale with an integrable
drift and a square-integrable martingale term. Taking expectations
therefore yields
\[\mathbb E [V(1,X_1)]= V(0,x_0) + \mathbb E \int_0^1 \partial_t V(t,X_t)+\frac{\sigma^2}{2} V_{xx}(t,X_t)\,dt +\mathbb E\int_0^1 V_x(t,X_t) \, dX_t, \]
and hence 
\[
J_{\mathrm{I}}(u^{\mathrm{I}},u^{\mathrm{II}*})
=V(0,x_0)-\frac{r_{\mathrm{I}}}{2}\mathbb E\int_0^1
\bigl|u^{\mathrm{I}}(t,X_t)-u^{\mathrm{I}*}(t,X_t)\bigr|^2\,dt
\le V(0,x_0),
\]
with equality for $u^{\mathrm{I}}=u^{\mathrm{I}*}$. This completes the proof.
\end{proof}
We omit the direct proof of Corollary~\ref{coro:recover_OU}.

\setlength{\emergencystretch}{3em}
\section{Calibration and empirical fit}\label{sec:empirical}

We examine the delayed halftime prediction in two methods. We first fit the NBA score model using scores and Kalshi pregame market quotes, and then ask whether its implied win probabilities agree with later market prices. In particular, we check whether the adjusted market prices are approximately uniform at the effective halftime predicted by this score fit. We then compare all six competitions by estimating effective halftime directly from the variance of market prices on the probit scale. This second approach uses market observations from training samples to select the effective halftime, and observations from testing samples to assess the distribution at that time. The NBA results allow us to compare the two approaches. Both approaches use Kalshi prices as proxies for win probabilities: the score-based fit uses pregame quotes, whereas the market-based approach also uses prices during play. We assess the calibration of these prices against game outcomes in Section~\ref{sec:market-calibration}. 

\subsection{NBA data and validation design}

The NBA sample contains 1,367 games played on 224 dates, from 15 April 2025 to 19 April 2026. We obtain scores from the versioned dataset of \citet{Moore2026} and historical one-minute candlesticks from \citet{Kalshi2026}. From the official play-by-play, we retrieve the score at the start of regulation and at the end of each of its 48 minutes of playing time, giving 49 score observations per game. These candlesticks instead cover one minute of wall-clock time: their clock continues to run during stoppages. All prices refer to a home-team win. For each candlestick, we use the midpoint of the bid and ask at its end. We take the last valid midpoint strictly before tip-off as $p^{i}$. To compare prices with the model, we associate each quote $P^i_t$ with elapsed playing time and the recorded score difference $(t,X_t^{\rho,i})$ at that moment.

To compare the NBA score models, we divide the sample into five folds, placing all games on a given date in the same fold so that training and evaluation do not share a day's games. Using only information available before play, we balance the groups by initial favourite strength, calendar month and season type (regular season, preseason, playoffs or play-in tournament). We fit each model on four folds and evaluate it on the remaining fold, repeating this procedure so that each game is evaluated once. For the comparison of distributions at the two times, 904 games have an accepted quote at both ordinary halftime and their effective halftime predicted by the training fit. 

\subsection{Calibration by pregame quote and score difference}

We measure time as a fraction of the 48-minute regulation game and let $X_{t}^{\rho,i}$ be the home score minus the away score, with $X_{0}^{\rho,i}=0$. The OU score model has drift $\mu^i-\rho X_{t}^{\rho,i}$ and diffusion coefficient $\sigma$. Within each fit, all games share the same $\rho$ and $\sigma$, while their strength parameters $\mu^i$ can differ.

A single game's score path provides limited information about its own underlying drift. We therefore use Kalshi's pregame quote as an external estimate of the teams' initial relative strength. For game $i$, write $M_{t}^{\rho,i}$ for the model-implied win probability at time $t$. We use the pregame quote as the starting value, so that $M_{0}^{\rho,i}=p^i$. 

Define $d_r(h)=\int_0^h e^{-ru}\,du$ for $r\ge0$, with $d_0(h)=h$. According to \eqref{eq:initial-ratio},  the condition $M_{0}^{\rho,i}=p^i$ then gives
\begin{align}
 \mu^i=\sigma \Phi^{-1}(p^{i})\frac{\sqrt{d_{2\rho}(1)}}{d_\rho(1)}.
 \label{eq:empirical-anchor}
\end{align}
Thus $\mu^i$ is determined by $\rho$, $\sigma$ and the pregame quote $p^i$, rather than being an additional free parameter. We estimate the two common parameters $\rho, \sigma$ from the one-minute score changes. For the normalized interval $\Delta=1/48$, the OU model gives the exact transition law
\begin{align}
 X_{t+\Delta}^{\rho,i}\mid X_{t}^{\rho,i}
 \sim N\big(e^{-\rho\Delta}X_{t}^{\rho,i}+\mu^i d_\rho(\Delta),
                 \sigma^2d_{2\rho}(\Delta)\big).
 \label{eq:empirical-transition}
\end{align}
We minimize the sum of the negative log densities in \eqref{eq:empirical-transition} over the 48 one-minute transitions within each training game and then across training games, 
\[
\min_{\rho \geq 0,\sigma>0} \sum_{i  }\sum_{k=0}^{47} \Big( \frac{1}{2}\log(2\pi\sigma^2 d_{2\rho}(\Delta))
+
\frac{
  \big(
    X_{(k+1)\Delta}^{\rho,i}
    - e^{-\rho\Delta} X_{k\Delta}^{\rho,i}
    - \mu^i d_\rho(\Delta)
  \big)^2
}{
  2\sigma^2 d_{2\rho}(\Delta)
}\Big),
\]
where $\mu^i$ is a function of $p^i,\rho,\sigma$ as in \eqref{eq:empirical-anchor}. We fit the Brownian benchmark by the same procedure with $\rho=0$. In this calibration we only use pregame quotes and score differences. In what follows, we use ``OU'' to refer to the score model; its associated win-probability process is the delayed Bass martingale.

The full-sample estimates give $\rho=0.6412$ and $\sigma=18.4027$, so the fitted score process has positive mean reversion. By \eqref{eq:halftime}, its effective halftime is $t_*\approx0.6504$, corresponding to 31.22 of the 48 regulation minutes. Across the five training fits, $\rho$ ranges from $0.6167$ to $0.6852$ and effective halftime from 30.97 to 31.65 minutes, indicating that these estimates are stable across the folds. Sections~\ref{sec:delayed-halftime-distribution} and \ref{sec:fit-beyond-marginal} examine whether this score fit also describes the adjusted market-price distribution at effective halftime and agrees with market prices throughout play.

\subsection{The delayed halftime distribution}\label{sec:delayed-halftime-distribution}

We now check whether adjusted market prices are approximately uniform near the effective halftime predicted by the score model, and compare them with prices at ordinary halftime. Each game uses the fit from the other four folds, so games in the same fold share fitted parameters and $t_*$. To account for their different pregame probabilities, we use the adjustment in \eqref{eq:half-pit}, $U_t^i=\Phi\big(\Phi^{-1}(P_t^i)-\sqrt2\,\Phi^{-1}(p^i)\big)$, where $P_t^i$ is the observed home-team market midpoint. Under the model, the adjusted probability is uniform at effective halftime for every initial probability.

The results show that, at ordinary halftime, the adjusted prices are more concentrated than the uniform distribution: their variance is $0.0550$, below $1/12$, and their Kolmogorov--Smirnov (KS) distance from the uniform distribution is $0.0993$. Near $t_*$, the distribution is much closer to the uniform distribution, with variance $0.0798$ and KS distance $0.0263$. The remaining variance shortfall may partly reflect price rounding, so we next compare the observations with a model reference that accounts for how prices are recorded.

In NBA samples, Kalshi bid and ask prices are quoted in one-cent increments. Their midpoints therefore lie on a $0.005$ grid, with observed endpoints $0.005$ and $0.995$. Rounding and these limits change the distribution after the nonlinear adjustment in \eqref{eq:half-pit}. The effect depends on the initial probability and can be substantial near an endpoint, making some tail values of the adjusted price harder to attain. Therefore, we simulate model-implied probabilities for each game at its actual quote time, round and cap them in the same way, and apply the same halftime adjustment. This gives a simulated reference that accounts for price rounding and the small shifts in quote timing.

Across 4,000 simulated samples, the variance of the adjusted prices has median $0.0790$ and central 95\% range $[0.0744,0.0836]$, which contains the variance of $0.0798$ observed in the market data. At effective halftime, all ten observed bin densities also lie within their respective pointwise 95\% simulation ranges (Figure~\ref{fig:bass-delayed-observed}, right panel). These results support the predicted delayed-halftime pattern in NBA market prices.

\subsection{Fit beyond a single marginal}\label{sec:fit-beyond-marginal}

\begin{figure}[H]
 \centering
\includegraphics[width=.72\textwidth]{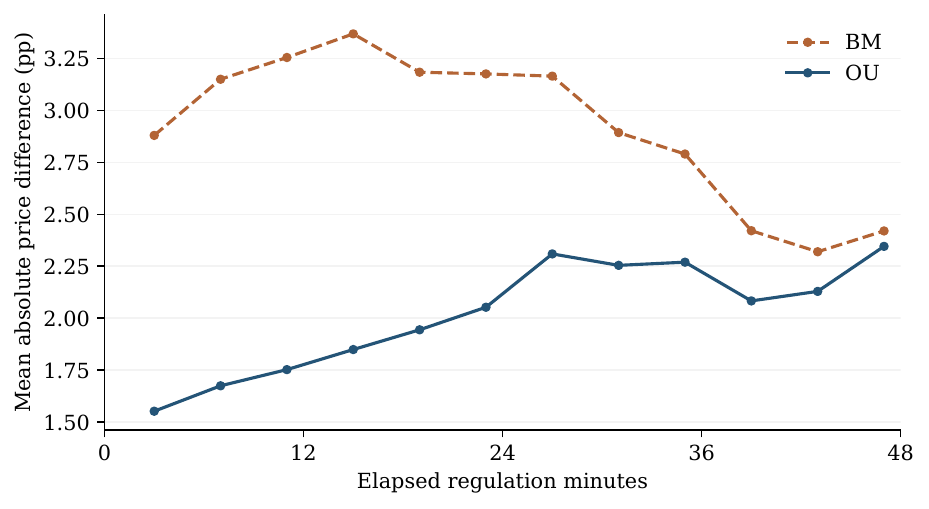}
 \caption{Mean absolute gaps between market prices and Brownian/OU model probabilities, by four-minute interval. Each game receives equal weight within an interval.}
 \label{fig:empirical-market-fit}
\end{figure}

We next examine whether the OU-implied probabilities agree with Kalshi prices throughout play, rather than only near effective halftime. We measure agreement by the market mean absolute error (MAE), the average absolute difference between model probabilities and observed market prices, expressed in percentage points (pp). We compare the Brownian and OU baselines on the same testing samples. To compute MAE, we first average over a game's valid quotes during active play between minutes 1 and 47, then average across games. The OU model reduces the market MAE from $2.95$ pp for the Brownian model to $2.02$ pp, a reduction of $31.45\%$ (Figure~\ref{fig:empirical-market-fit}).

Quote rounding, trading noise and reaction delays may contribute to the remaining gap. Prices may also reflect possession or unexpected events omitted from the score model. Therefore, the MAE need not arise entirely from systematic shortcomings of the OU specification.

\subsection{Market-price calibration across  competitions}\label{sec:competitions}

We next ask whether the delayed halftime pattern extends beyond the NBA. We compare NBA and WNBA basketball, NCAA men's and women's basketball, NFL American football and NHL ice hockey. In total, the matched sample contains 13,323 games played between April 2025 and November 2026. Kalshi coverage is incomplete and differs across competitions, so these samples do not cover the same calendar period or complete seasons. Prices come from \citet{KalshiCross2026}. Scores come from \citet{Moore2026} for the NBA, from SportsDataverse \citep{SportsDataverse2026} for the WNBA and NCAA, from nflverse \citep{nflverse2026} for the NFL and from ESPN \citep{ESPN2026} for the NHL.

In each competition, we observe prices in the same way as in the NBA comparison. To read the price at a given time, such as $t=1/2$ or $t=t_*$, we take the latest valid candlestick completed during active play strictly before that time, and require it to be no more than half a regulation minute old. All six competitions use five folds, placing all games on a date in the same fold, and the effective halftime used for a game is fitted on the other four folds.

We retain the notation $P_t^i$ and $p^i$ for market and pregame prices. For this market-based fit, all six competitions use the pregame-quote restriction $0.2<p<0.8$, supported by the calibration checks in Section~\ref{sec:market-calibration}. This restriction also reduces the effect of rounding near zero and one, as discussed in Section~\ref{sec:delayed-halftime-distribution}.

Here we estimate effective halftime directly from market prices, rather than from a score-model fit. With $z^i=\Phi^{-1}(p^i)$, define the adjusted probit $R^i_t=\Phi^{-1}(P^i_t)-\sqrt2\,z^i$, so that $U_t^i=\Phi(R_t^i)$ as in \eqref{eq:half-pit}. In the delayed Bass model, $R^i_{t_*}$ is standard normal regardless of the initial probability. Separately for each competition, we therefore estimate $t_*$ as the time when the sample variance of $R$ across the training games reaches one.

To locate this time, we compute the training-sample variance on a grid from 25\% to 90\% of regulation, in steps of 0.625 percentage points. Both sampling noise and changes in the available games make the empirical variance curve locally noisy and non-monotonic. We therefore fit a nondecreasing curve by isotonic regression. The first point at which this fitted curve reaches one, with linear interpolation between neighbouring grid points, defines $t_*$.

Matching the variance of $R$ to $1$ does not imply that $R$ is standard normal, or equivalently that $U$ is uniform. As additional checks on the validation games, we therefore examine the mean of $R$ and compare the distribution of $U$ with the uniform law using the KS distance.

\subsection{Validation across competitions}\label{sec:cross-validation}

Table~\ref{tab:competition-cohorts} reports the resulting sample sizes and fitted effective halftimes. Of 13,323 matched games, 8,998 satisfy the pregame-quote restriction. Among these, 5,240 have valid prices both at ordinary halftime and at their fitted effective halftime.

\begin{table}[!htbp]
 \centering\small
 \setlength{\tabcolsep}{4.7pt}
 \begin{tabular}{lrrrrr}
 \toprule
 Competition & Matched games & Initial range & Both times & $t_*$ (\%) & Fold range (\%)\\
 \midrule
 NBA & 1,367 & 1,052 & 695 & 65.6 & 64.9--66.0 \\
 WNBA & 627 & 475 & 323 & 63.8 & 61.9--64.6 \\
 NCAA men & 5,205 & 3,220 & 2,103 & 64.6 & 64.2--64.9 \\
 NCAA women & 4,019 & 2,196 & 1,139 & 66.1 & 64.6--67.0 \\
 NFL & 400 & 350 & 212 & 67.2 & 66.1--69.0 \\
 NHL & 1,705 & 1,705 & 768 & 61.4 & 59.8--61.7 \\
 \bottomrule
 \end{tabular}
 \caption{Common samples and effective halftimes. Initial range means
 $0.2<p<0.8$. Both times counts games with a valid quote at ordinary halftime and at their fitted effective halftime. All counts refer to games. The $t_*$ column gives the
 full-sample variance fit; fold ranges summarize the five training fits.}
 \label{tab:competition-cohorts}
\end{table}

\begin{figure}[!htbp]
 \centering
 \includegraphics[width=\textwidth]{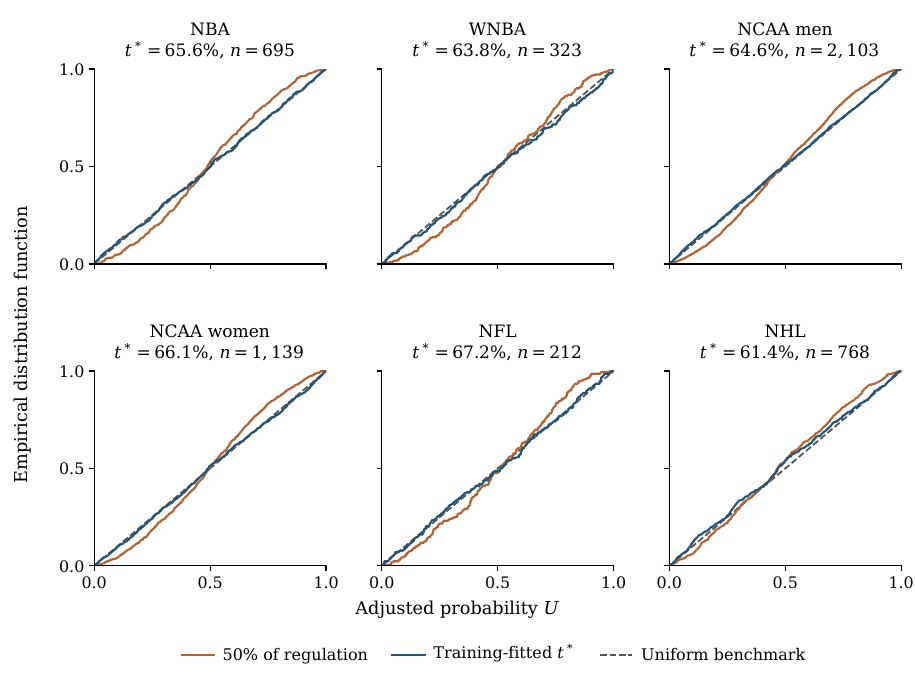}
 \caption{A delayed halftime pattern across six competitions. For the same
 games, each panel shows the empirical distribution function of the adjusted
 price $U$ at ordinary halftime and at the effective halftime $t_*$, fitted on
 the other four  folds. The diagonal is
 the uniform reference.}
 \label{fig:cross-cdf}
\end{figure}

Figure~\ref{fig:cross-cdf} compares, for these games, the distribution of the adjusted price $U$ at ordinary halftime, $t=1/2$, and at the fitted effective halftime, $t=t_*$. At $t=1/2$, the adjusted prices are more concentrated than a uniform distribution in all six competitions: the variance of the adjusted probit $R$ lies between $0.552$ and $0.696$, well below one (Table~\ref{tab:competition-diagnostics}). The fitted effective halftimes are later than $1/2$. In the four basketball competitions they lie near two-thirds of regulation: 65.6\% in the NBA, 63.8\% in the WNBA, 64.6\% in NCAA men's basketball and 66.1\% in NCAA women's basketball, or approximately 31.5, 25.5, 25.8 and 26.4 minutes. The NFL and NHL show a similar delay, at 67.2\% and 61.4\% of regulation. At $t=t_*$, the adjusted prices are broadly flat (Figures~\ref{fig:cross-hist} and \ref{fig:cross-cdf}): the variance of $R$ lies between $0.953$ and $1.087$, its mean is close to zero, and the KS distance of $U$ from uniform is smaller than at $t=1/2$ in every competition.

\begin{table}[!htbp]
 \centering\small
 \setlength{\tabcolsep}{5pt}
 \begin{tabular}{lrrrrrr}
 \toprule
 & \multicolumn{2}{c}{$\operatorname{Var}(R)$} & \multicolumn{2}{c}{$\overline R$} & \multicolumn{2}{c}{KS distance of $U$}\\
 Competition & $t=0.5$ & $t=t_*$ & $t=0.5$ & $t=t_*$ & $t=0.5$ & $t=t_*$\\
 \midrule
NBA & 0.553 & 1.037 & -0.022 & -0.014 & 0.0844 & 0.0166 \\
WNBA & 0.566 & 1.087 & 0.052 & 0.059 & 0.0996 & 0.0361 \\
NCAA men & 0.585 & 0.984 & -0.030 & -0.028 & 0.0841 & 0.0170 \\
NCAA women & 0.577 & 1.019 & -0.007 & 0.020 & 0.0837 & 0.0185 \\
NFL & 0.552 & 0.953 & -0.015 & -0.018 & 0.1028 & 0.0341 \\
NHL & 0.696 & 0.980 & -0.066 & -0.054 & 0.0688 & 0.0455 \\
 \bottomrule
 \end{tabular}
 \caption{Diagnostics on the same validation games at both times. Variances are computed with Bessel's correction; the mean columns give sample averages. KS denotes distance from
 the continuous uniform law.}
 \label{tab:competition-diagnostics}
\end{table}

Because the NBA is included in both approaches, we can check whether the two estimates of its effective halftime are consistent. The score-based fit, which does not use any prices after the start of a game, predicts an effective halftime of 31.22 minutes, or about 65.0\% of regulation; the market-variance fit places it at 65.6\%. The two estimates are close, which provides indirect support for using market prices as informative probability proxies in this comparison.

\subsection{Do Kalshi prices calibrate win probabilities?}\label{sec:market-calibration}

At the start of this section, we assumed that Kalshi prices are accurate win probabilities: the score-based approach for the NBA uses the pregame price $p$, and the market-based approach across competitions uses prices throughout the game. We now test this assumption against the actual results of the games.

For each of the 13,323 games described in Section~\ref{sec:competitions}, let $Y$ be the payout of the home team's contract. A necessary condition for an accurate price $P$ is $\E[Y\mid P]=P$; prices with this property are called \emph{calibrated}. We therefore fit the probit regression
\begin{align}
 \E[Y\mid P]=\Phi\big(\alpha+\beta\,\Phi^{-1}(P)\big)
 \label{eq:recalibration}
\end{align}
by maximum likelihood \citep{Cox1958}. Calibrated prices correspond to $\alpha=0$ and $\beta=1$. A slope $\beta>1$ means that prices are too close to one-half, and $\beta<1$ means that they are too extreme. We test $(\alpha,\beta)=(0,1)$ with a Wald test based on robust standard errors; when several prices from the same game are pooled, the standard errors are clustered by game.

\begin{table}[!htbp]
 \centering\small
 \setlength{\tabcolsep}{5pt}
 \begin{tabular}{lrrrrr}
 \toprule
 Competition & Games & Mean $p$ & Home wins & $\hat\beta$ (s.e.) & $p$-value\\
 \midrule
 NBA & 1,367 & 0.556 & 0.557 & 1.01 (0.06) & 0.98 \\
 WNBA & 627 & 0.549 & 0.558 & 0.91 (0.09) & 0.52 \\
 NCAA men & 5,205 & 0.653 & 0.651 & 1.02 (0.03) & 0.75 \\
 NCAA women & 4,019 & 0.600 & 0.602 & 1.02 (0.03) & 0.64 \\
 NFL & 400 & 0.554 & 0.530 & 0.96 (0.13) & 0.53 \\
 NHL & 1,705 & 0.538 & 0.531 & 0.96 (0.13) & 0.83 \\
 \midrule
 All & 13,323 & 0.604 & 0.604 & 1.01 (0.02) & 0.76 \\
 $0.2<p<0.8$ & 8,998 & 0.537 & 0.536 & 0.92 (0.03) & 0.07 \\
 \bottomrule
 \end{tabular}
 \caption{Pregame prices and results. Mean $p$: mean pregame price of the
 home team; home wins: mean payout of the home contract. $\hat\beta$: slope
 in \eqref{eq:recalibration} with robust standard error; $p$-value: Wald
 test of $(\alpha,\beta)=(0,1)$.}
 \label{tab:price-calibration}
\end{table}

Table~\ref{tab:price-calibration} reports, for each competition and for all games pooled, the number of games, the mean pregame price of the home team, the frequency of home wins, and the estimated slope with the $p$-value of the Wald test. In every competition, the mean price and the frequency of home wins differ by less than 2.5 percentage points, and the test does not reject calibration. Pooled over all games, the mean price is $0.604$, the home team wins $60.4\%$ of the games, and $\hat\beta=1.01$ $(0.02)$. Pregame prices, at $t=0$, are therefore accurate probability forecasts in this sense.

\begin{table}[!htbp]
 \centering\small
 \setlength{\tabcolsep}{5pt}
 \begin{tabular}{lrrrrrr}
 \toprule
 & \multicolumn{3}{c}{All games} & \multicolumn{3}{c}{$0.2<p<0.8$}\\
 \cmidrule(lr){2-4}\cmidrule(lr){5-7}
 Time & Prices & $\hat\beta$ (s.e.) & $p$-value & Prices & $\hat\beta$ (s.e.) & $p$-value\\
 \midrule
 25\% & 9,453 & 1.06 (0.02) & 0.02 & 6,508 & 1.00 (0.03) & 0.56 \\
 50\% & 10,077 & 1.08 (0.02) & $<0.001$ & 7,041 & 1.01 (0.02) & 0.71 \\
 $t_*$ & 9,389 & 1.06 (0.02) & 0.006 & 6,636 & 1.02 (0.02) & 0.66 \\
 75\% & 9,389 & 1.06 (0.02) & 0.001 & 6,712 & 1.03 (0.02) & 0.30 \\
 \bottomrule
 \end{tabular}
 \caption{Prices during the game, pooled over the six competitions. Time:
 fraction of regulation; $t_*$ is each competition's effective halftime
 (Table~\ref{tab:competition-cohorts}). Prices: games with a usable price at
 that time.}
 \label{tab:ingame-calibration}
\end{table}

For prices during the game, we use 25\%, 50\% and 75\% of regulation and each competition's effective halftime $t_*$ from Table~\ref{tab:competition-cohorts}. The results are presented in Table~\ref{tab:ingame-calibration}. Over all games, the slope exceeds one at every time and the test rejects calibration at the 5\% level. The deviation comes from games with a clear pregame favourite, in which prices during the game are too close to one-half. This is the favourite--longshot bias documented for betting and prediction markets \citep{SnowbergWolfers2010,PageClemen2013,BurgiDengWhelan2025}. When we restrict the initial strength difference to $0.2<p<0.8$, the slopes lie between $1.00$ and $1.03$ and no test rejects; stacking the four times (26,897 prices from 8,901 games) gives $\hat\beta=1.02$ $(0.02)$. This justifies restricting the cross-competition comparison in Sections~\ref{sec:competitions} and \ref{sec:cross-validation} to games with $0.2<p<0.8$.

These results agree with earlier evidence that prediction-market prices are good probability forecasts shortly before settlement, including on Kalshi \citep{PageClemen2013,BurgiDengWhelan2025}. For further evidence on the accuracy and calibration of prediction markets, see \citet{WolfersZitzewitz2004} and \citet{Le2026}.

\section{Conclusion}\label{sec:conclusion}

We have introduced delayed Bass martingales to describe a systematic
departure from Aldous's halftime principle. When the score difference is
mean reverting, its win martingale follows the Bass martingale with a
deterministic time change. Effective halftime occurs
when half of the final-score variance has been revealed, and the adjusted
win probability is then exactly uniformly distributed. A quadratic
stochastic game provides one mechanism for these dynamics: in the
constructed equilibrium, trailing teams increase their scoring effort
while leaders moderate it.

The empirical evidence supports this delayed-halftime prediction. In the NBA, a model fitted to scores and pregame quotes predicts effective halftime near 31 minutes, where adjusted market prices are approximately uniform, and gives a closer fit to prices throughout play than the Brownian benchmark. The market-based comparison across six competitions provides further support: adjusted prices become approximately uniform near two-thirds of regulation time. These results support delayed Bass martingales as a parsimonious benchmark model for the evolution of win probabilities in sports games.

\end{document}